\documentclass[11pt]{article}
\usepackage[numbers,sort&compress]{natbib}
\usepackage{enumerate}
\usepackage{tikz}
\usepackage{pgfplots}
\usepackage{amscd}
\usepackage{amsmath}
\usepackage{latexsym}
\usepackage{amsfonts}
\usepackage{amssymb}
\usepackage{amsthm}
\usepackage{verbatim}
\usepackage{mathrsfs}
\usepackage{enumerate}
\usepackage{hyperref}
\usetikzlibrary{patterns}
\theoremstyle{plain}\newtheorem{definition}{Definition}[section]
\theoremstyle{definition}\newtheorem{theorem}{Theorem}[section]
\theoremstyle{plain}\newtheorem{lemma}[theorem]{Lemma}
\theoremstyle{plain}
\theoremstyle{plain}\newtheorem{prop}[theorem]{Proposition}
\theoremstyle{remark}
\theoremstyle{definition}
\usepackage{xcolor}

\newcommand{\B}{\Big}

\newcommand{\s}{\mathrm{div}}
\newcommand{\R}{\mathbb{R}}
\newcommand{\be}{\begin{equation}}
\newcommand{\ee}{\end{equation}}
\newcommand{\ba}{\begin{aligned}}
	\newcommand{\ea}{\end{aligned}}

\newcommand{\f}{\frac}

\newcommand{\ben}{\begin{enumerate}}
	\newcommand{\een}{\end{enumerate}}

\newcommand{\Rmnum}[1]{\expandafter\@slowromancap\romannumeral #1@}

\definecolor{pressurefill}{RGB}{213,232,246}
\definecolor{gradientfill}{RGB}{249,232,201}
\definecolor{comparisonline}{RGB}{39,86,119}
\tikzset{
	exponent plot/.style={every node/.style={font=\footnotesize},line cap=round},
	exponent border/.style={line width=.85pt},
	exponent guide/.style={black!24,thin,densely dotted},
	exponent tick/.style={thin},
	exponent condition/.style={font=\scriptsize,align=center,inner sep=1.5pt},
	exponent leader/.style={thin,black!65},
	exponent marker/.style={circle,fill=black,inner sep=0pt,minimum size=3.5pt}
}

\allowdisplaybreaks[1]
\numberwithin{equation}{section}
\begin{document}
	\title{Energy
identity of weak solutions in the MHD equations  via the pressure  }
		\author{ Yulin Ye\footnote{  School of Mathematics and Statistics,
				Henan University,
				Kaifeng, 475004,
				P. R. China Email: ylye@vip.henu.edu.cn   },~~Pu Wang\footnote{School of Mathematics and Statistics, Henan University, Kaifeng, 475004, P.~R.~China. Emails: wangpu.math@henu.edu.cn, wangpu980809@163.com}
~~and~~Yanqing Wang\footnote{Corresponding author. Department of Mathematics and Information Science, Zhengzhou University of Light Industry, Zhengzhou, Henan  450002,  P. R. China Email: wangyanqing20056@gmail.com}}
 \date{}
 \maketitle

\begin{abstract}
In this paper, by means of the  renormalized technique   for   energy conservation recently proposed by Demmel and Wiedemann in \cite{[DW]},        we 
  establish energy equality criteria  for Leray--Hopf weak solutions of the
three-dimensional incompressible magnetohydrodynamic equations
via the pressure only. To exploit the transport effect of this system, 
the Els\"asser variables is used, but no viscosity coefficient restriction is required, which improves previous Lions-Shinbrot  energy class in terms of both the velocity and the   magnetic field
in the MHD equations.

\end{abstract}
 	\noindent {\bf MSC(2020):}\quad 35B65, 35D30, 76D05 \\\noindent
	 {\bf Keywords:} {Magnetohydrodynamics, Leray--Hopf weak
	 	solutions, energy equality, total pressure, pressure gradient.
	\section{Introduction}
	\label{intro}
	\setcounter{section}{1}\setcounter{equation}{0}
	
We study energy equality for Leray--Hopf weak solutions
of the following three-dimensional incompressible magnetohydrodynamic (MHD)
equations  
\begin{equation}\label{eq:mhd}
	\begin{cases}
		\partial_t u+(u\cdot\nabla)u-(b\cdot\nabla)b-\nu\Delta u+\nabla\pi=0,\\
		\partial_t b+(u\cdot\nabla)b-(b\cdot\nabla)u-\eta\Delta b=0,\\
		\s u=\s b=0,\\
		(u,b)|_{t=0}=(u_0,b_0).
	\end{cases}
\end{equation}
Here $u$ is the velocity, $b$ is the magnetic field, and
$\pi=p_{\mathrm{fluid}}+|b|^2/2$ is the total pressure. The viscosity
$\nu$ and magnetic diffusivity $\eta$ are positive, and the
divergence-free initial fields $u_0$ and $b_0$ belong to $L^2(\R^3)$.
The pressure is given by the following Riesz-transform representation
\begin{equation}\label{eq:riesz}
	\pi=\sum_{i,j=1}^3R_iR_j(u_i u_j-b_i b_j),
	\qquad
	\widehat{R_j f}(\xi)=-\frac{\mathrm i\xi_j}{|\xi|}\widehat f(\xi).
\end{equation}

The Leray--Hopf weak solutions of the MHD equations \eqref{eq:mhd} was constructed by Sermange and Temam in \cite{[ST]}. Weak solutions of the MHD equations  \eqref{eq:mhd} 
satisfy the energy inequality
\be\label{eimhd}	\tfrac12\left(\|u_{0} \|_2^2+\|b_{0}\|_2^2\right)+\int_0^T \nu\|\nabla u(t)\|_2^2+\eta\|\nabla b(t)\|_2^2 d\tau= \tfrac12\left(\|u(T)\|_2^2+\|b(T)\|_2^2\right)
		 \ee
rather than energy  equality.

In recent years, there has been tremendous interest in the study the validity of the energy equality of the weak solutions of the MHD equations \eqref{eq:mhd}. The energy conservation Serrin type  criteria in terms of the velocity or the gradient of the velocity 
in critical spaces of the MHD equations \eqref{eq:mhd} can be found in \cite{[YJ],[WZCZ],[WZ],[TW],[WWYY]}.
Lions-Shinbrot,  Beirao da Veiga-Yang and Berselli-Chiodaroli   type
conditions implying energy equality for weak solutions  based on both the velocity and the magnetic field or the gradient both of the velocity and   the magnetic field in super critical spaces of the MHD equations \eqref{eq:mhd}  were derived in \cite{[Zeng],[Kim],[TW2],[Eguchi1],[WWYY]}. 
Energy equality criteria
allowing   the magnetic field to be  strictly weaker than the velocity for the MHD equations \eqref{eq:mhd} in   Besov-Lorentz type spaces are referred to  
\cite{[Eguchi1],[Eguchi2],[EguchiNA]}. It is known that
weak solutions of  the MHD equations \eqref{eq:mhd}  are regular if the physical quantity such as the velocity, its the gradient only or a combination of the pressure and the   magnetic field is in critical spaces (see \cite{[Zhoupm],[CMZ],[HX],[HW],[Wu],[FJNY]}). Just the pressure in critical or sub-critical  spaces guarantees the regularity weak solutions of  the MHD equations \eqref{eq:mhd}  provided   $\nu=\eta$ (see \cite{[FJNY],[CW]}).
Comparing known energy conservation    criteria and regularity criteria in the MHD equations \eqref{eq:mhd},   to the knowledge of authors, we notice that there is no   research involving  sufficient conditions for weak solutions keeping the energy balance law via the pressure in the MHD equations. However, the pressure ensures the energy equality of weak solutions in the Navier-Stokes equations. Precisely, Kukavica \cite{[Kukavica]} proved energy equality from local square
integrability of the pressure in the Navier-Stokes equations.
Wang, Yang, and Ye
\cite{[WYY]} obtained energy equality  considered a suitable
weak Navier--Stokes solution with first potential blow-up time $T^*$ via the pressure.
Very recently, Wang, Wei and Ye \cite{[WWY26]} deduced 
the following energy conservation class  
\begin{itemize}
	\item $\Pi\in L^p(0,T;L^q(\mathbb{R}^{3})), \text{with} ~\left\{ \ba &1/p+1/q=1, 2\le q\le\infty,\\&1/p+3/q= 2, 3/2\le q<2;\ea\right.;$  	 
	\item $\nabla\Pi\in L^p(0,T;L^q(\mathbb{R}^{3})), \text{with} ~\left\{ \ba &1/p+3/q= 3,  1\le q\le6/5\\&2/p+3/q= 7/2,  6/5\le q\le2;\ea\right. $ \label{EIL004}
\end{itemize}
in 
the incompressible Navier--Stokes equations. The objective of this paper is to study energy
identity of weak solutions in the MHD equations  via the pressure. We formulate our result as follows.
\begin{theorem}\label{thm1.1}     
	Let $(u,b,\pi)$ be a Leray--Hopf weak solution of \eqref{eq:mhd} in the sense
	of Definition~\ref{weaksolu}. Suppose that $\pi\in L^p(0,T;L^q(\mathbb{R}^{3}))$ for a pair in
	\begin{equation}\tag{P}\label{eq:P}
		\begin{alignedat}{2}
			&\frac1p+\frac3q\le 2,       &\qquad &\frac32\le q<2,\\
			&\frac1p+\frac1q\le 1,       &       &2\le q\le\infty,
		\end{alignedat}
	\end{equation}
	or that $\nabla\pi\in L^p(0,T;L^q(\mathbb{R}^{3}))$ for a pair in
	\begin{equation}\tag{G}\label{eq:G}
		\begin{alignedat}{2}
			&\frac1p+\frac3q\le 3,           &\qquad &1\le q\le\frac65,\\
			&\frac2p+\frac3q\le\frac72,      &       &\frac65\le q\le\infty.
		\end{alignedat}
	\end{equation}
	Then 
	\begin{equation}\label{eq:energy}
		\ba &\frac12\left(\|u(t)\|_{L^{2}(\mathbb{R}^{3})}^2+\|b(t)\|_{L^{2}(\mathbb{R}^{3})}^2\right)+\int_s^t \nu\|\nabla u(t)\|_{L^{2}(\mathbb{R}^{3})}^2+\eta\|\nabla b(t)\|_{L^{2}(\mathbb{R}^{3})}^2 d\tau\\
=& 
	\frac12\left(\|u(s)\|_{L^{2}(\mathbb{R}^{3})}^2+\|b(s)\|_{L^{2}(\mathbb{R}^{3})}^2\right).	 
	\ea\end{equation}
\end{theorem}

In view of the pressure representation \eqref{eq:riesz} and Calderon-Zygmund theorem, we have
\begin{equation}\label{eq:field-to-pressure}
		\|\pi\|_{L^2(0,T; L^2(\mathbb{R}^{3}))}
		\leq C(\|u\|_{L^4(0,T; L^4 (\mathbb{R}^{3}))}^2
+\|b\|_{L^4(0,T; L^4 (\mathbb{R}^{3}))}^2).
\ee
The interpolation help us to deduce from 
\be\label{Shinb}
u \in L^{p_{1}}(0,T;L^{q_{1}}(\mathbb{R}^{3})), b\in L^{p_{2}}(0,T;L^{q_{2}}(\mathbb{R}^{3}))~\text{with}~\left\{\ba
&\f{2}{p_{i}}+
 \f{2}{q_{i}}=1~\text{and}~q_{i}\geq 4,\\
&  \f{1}{p_{i}}+
 \f{3}{q_{i}}=1\ \text{and} ~3<q_{i}\leq  4, 
\ea\right.\ee
that     $ u, b\in L^4(0,T; L^4 (\mathbb{R}^{3})).$ Hence,   Theorem   \ref{thm1.1} is an improvement of 
corresponding Lions-Shinbrot   and Beirao da Veiga-Yang results in \cite{[Zeng],[Kim],[TW2]}. 

In addition, unlike the   regularity criteria in \cite{[FJNY],[CW],[Zhoupm]} for the 3D MHD equations in terms of the pressure requires  the magnetic field or $\nu=\eta$, energy conservation sufficient conditions in  \ref{thm1.1} are just in terms of the pressure without the  viscosity coefficient restriction. 
Moreover, the deduction is completed different from previous works \cite{[Eguchi1],[Eguchi2],[EguchiNA],[YJ],[WZCZ],[WZ],[TW],[Kim],[TW2],[Eguchi1],[WWYY]}
for the MHD equations. Here, we apply the    renormalized technique   for   energy conservation recently introduced  by Demmel and Wiedemann in \cite{[DW]} to prove this theorem. The    renormalized technique is  initialled in the study of the   transport equation by DiPerna   and   Lions in
\cite{[DL]}. Since there exist the interaction between the velocity and the  magnetic field, the 
the    renormalized method for the Navier-Stokes can not be applied directly to deduce the energy class via the pressure only.
To  avoid a combination of  the pressure and the magnetic field, we invoke the famous Els\"asser variables \cite{Elsasser1950} 
\begin{equation}\label{3.1}
	Z^\pm=u\pm b,\qquad u=\tfrac12(Z^++Z^-),\qquad b=\tfrac12(Z^+-Z^-),
\end{equation}
in the deduction of this theorem.
We reformulate the MHD equations as 
\begin{equation}\label{3.2}
	\partial _{t}Z^\pm+(Z^\mp\cdot\nabla)Z^\pm
	-\frac{\nu+\eta}{2}\Delta Z^\pm
	-\frac{\nu-\eta}{2}\Delta Z^\mp+\nabla\pi=0,\qquad
	\s Z^\pm=0.
\end{equation}
This also allows us to make full use of the transport effect of the MHD equations. 
The first step is to show that
$$
	\begin{aligned}
			&\int_{\R^3}\beta(Z^{\pm}_i(t)) d x-\int_{\R^3}\beta(Z^{\pm}_i(s)) d x
+\int_s^t\int_{\R^3}\beta''(Z^{\pm}_i)(\mu\nabla u_i\pm \eta \nabla b_i)\cdot\nabla Z^{\pm}_i dxd\tau\\
&\qquad=-\int_s^t\int_{\R^3} \partial_i \pi \beta^{'}(Z^{\pm}_i) dxd\tau.\end{aligned}
$$
under the hypothesis $Z^\pm\cdot\nabla\pi\in L^1(0,T;L^1\mathbb{R}^{3})$. The second step get

 \section{ Preliminaries}\label{sec2}

\setcounter{section}{2}\setcounter{equation}{0}
 For a Banach space $X$ and $1\le p\le\infty$, $L^p(0,T;X)$ is the
 Bochner space of strongly measurable $X$-valued functions whose norm
 belongs to $L^p(0,T)$. We write $\langle f,g\rangle$ for the $L^2$
 inner product. The inhomogeneous and homogeneous Sobolev norms on
 $\mathbb R^3$ are given by
 \[
 \|f\|_{H^s}^2=\int_{\mathbb R^3}(1+|\xi|^2)^s|\widehat f(\xi)|^2 d\xi,
 \qquad
 \|f\|_{\dot H^s}^2=\int_{\mathbb R^3}|\xi|^{2s}|\widehat f(\xi)|^2 d\xi .
 \]
 The symbol $\lesssim$ denotes an inequality up to a positive constant
 independent of the limiting parameters in the estimate.

  For the convenience  of reader, we present the definitions of the Leray-Hopf weak solutions   to the incompressible  MHD
equations.
\begin{definition}[{Leray--Hopf weak solutions of the incompressible MHD equations}]
	\label{weaksolu}
A triple $(u,b,\pi)$ is a Leray--Hopf weak solution of \eqref{eq:mhd}
in the sense used here if $\pi$ is given by \eqref{eq:riesz},
\begin{equation}\label{eq:class}
	u,b\in C_w([0,T];L^2(\mathbb R^3))
	\cap L^\infty(0,T;L^2(\mathbb{R}^{3}))\cap L^2(0,T;H^1(\mathbb{R}^{3})) ,
\end{equation}
and the following conditions hold.
\begin{enumerate}[(1)]
	\item \textbf{Divergence-free condition.}
	For each $t\in[0,T]$ and $\phi\in C_c^\infty(\mathbb R^3)$,
	\[
	\int_{\mathbb R^3}u(t)\cdot\nabla\phi d x
	=\int_{\mathbb R^3}b(t)\cdot\nabla\phi d x=0.
	\]
	\item \textbf{Distributional formulation.}
	For every $\varphi\in C_c^\infty(Q(0,T;;\mathbb R^3)$,
	\begin{align*}
		\int_{Q(0,T;}\bigl[u\cdot\partial(0,T;\varphi+\nu u\cdot\Delta\varphi
		+(u\otimes u-b\otimes b):\nabla\varphi
		+\pi\,\s\varphi\bigr] d xd t&=0,\\
		\int_{Q(0,T;}\bigl[b\cdot\partial(0,T;\varphi+\eta b\cdot\Delta\varphi
		+(b\otimes u-u\otimes b):\nabla\varphi\bigr] d x d t&=0.
	\end{align*}
	Here $(a\otimes c)_{ij}=a_i c_j$,
	$(\nabla\varphi)_{ij}=\partial_j\varphi_i$, and
	$A:B=\sum_{i,j}A_{ij}B_{ij}$. The weakly continuous representatives
	attain $(u_0,b_0)$ at $t=0$.
	\item \textbf{Energy inequality.}
	For every $t\in[0,T]$,
	\[
	E(t)+\int_0^t D(\tau) d\tau\le E(0).
	\]
\end{enumerate}
\end{definition}

For a measurable set $\Omega$, define
$\mu_f(\lambda)=|\{x\in\Omega:|f(x)|>\lambda\}|$. For $1\le p<\infty$
and $1\le r\le\infty$, the Lorentz quasi-norm is
\[
\|f\|_{L^{p,r}(\Omega)}=
\begin{cases}
	\displaystyle
	\left(p\int_0^\infty\lambda^r\mu_f(\lambda)^{r/p}
	\frac{d\lambda}{\lambda}\right)^{1/r}, &r<\infty,\\[6pt]
	\displaystyle\sup_{\lambda>0}\lambda\mu_f(\lambda)^{1/p}, &r=\infty.
\end{cases}
\]
We use $L^{\infty,\infty}=L^\infty$. We recall two standard facts.
\begin{itemize}
	\item For $1\le p_0,p_1<\infty$ with $p_0\ne p_1$,
	$1\le r_0,r_1,r\le\infty$, and $0<\theta<1$, real
	interpolation gives \cite{[BL]}
	\begin{equation}\label{Interpolation characteristic}
		(L^{p_0,r_0}(\mathbb R^n),L^{p_1,r_1}(\mathbb R^n))_{\theta,r}
		=L^{p,r}(\mathbb R^n),\qquad
		\frac1p=\frac{1-\theta}{p_0}+\frac{\theta}{p_1},
	\end{equation}
	with equivalent quasi-norms.
	\item Each Riesz transform is of weak type $(1,1)$
	\cite{[Duoandikoetxea]}.
	\begin{equation}\label{brl}
		\|R_j f\|_{L^{1,\infty}(\mathbb R^n)}\le C\|f\|_{L^1(\mathbb R^n)}.
	\end{equation}
\end{itemize}

The energy-class bounds imply the following estimates for the
normalized total pressure, which are essential for the proof of the main results.
\begin{lemma}\label{lem2.1}
	Let $(u,b,\pi)$ be a Leray--Hopf weak solution of \eqref{eq:mhd}
	in the sense of Definition~\ref{weaksolu}. Then
	\be\label{2.4}
\pi \in L^1(0,T;L^3(\mathbb{R}^3))\cap L^\infty(0,T;L^{1,\infty}(\mathbb{R}^3));
	\ee
	and 
	\be\label{2.5}
	~\nabla \pi \in L^1(0,T;L^{\f{3}{2}}(\mathbb{R}^3))\cap L^2(0,T;L^{1,\infty}(\mathbb{R}^3)).
	\ee
\end{lemma}
\begin{proof}
Recall \eqref{eq:riesz}, then at almost every time, applying the strong $(3,3)$ and weak $(1,1)$ estimates
for the Riesz operators  $R_jR_k$ \eqref{brl} together with the H\"older inequality  give 
\begin{align*}
	\|\pi\|_{L^{3}(\mathbb{R}^{3})}
	&\leq C\sum_{j,k}\|R_iR_j(u_i u_j-b_i b_j)\|_{L^{3}(\mathbb{R}^{3})}\leq C\|u\|_{L^{6}(\mathbb{R}^{3})}^2+\|b\|_{L^{6}(\mathbb{R}^{3})}^2,\\
	\|\pi\|_{L^{1,\infty}(\mathbb{R}^3)}
	&\leq C\sum_{j,k}\|R_iR_j(u_i u_j-b_i b_j)\|_1\leq C\|u\|_{L^{2}(\mathbb{R}^{3})}^2+\|b\|_{L^{2}(\mathbb{R}^{3})}^2,
\end{align*}
which perferming the time integration yields 
\be	\label{2.6}\ba
	\|\pi\|_{L^1(0,T;L^3\mathbb{R}^{3})}
	&\leq C\|u\|_{L^2(0,T;L^6(\mathbb{R}^{3}))}^2+\|b\|_{L^2(0,T;L^6(\mathbb{R}^{3}))}^2,\\
	\|\pi\|_{L^\infty(0,T;L^{1,\infty}(\mathbb{R}^{3}))}
	&\leq C\|u\|_{L^\infty(0,T;L^2(\mathbb{R}^{3}))}^2+\|b\|_{L^\infty(0,T;L^2(\mathbb{R}^{3}))}^2.
\ea\ee
Thus, we have the desired result \eqref{2.4}. 

To obtain \eqref{2.5}, using the divergence-free condition and \eqref{eq:riesz}, we obtain 
\begin{equation}\label{2.7}
	\begin{aligned}
		\partial_i\pi
		&=\sum_{j,k=1}^3 R_iR_j\partial_k (u_k u_j-b_k b_j)\\
		&=\sum_{j=1}^3 R_iR_j\big((u\cdot\nabla)u_j-(b\cdot\nabla)b_j\big).
	\end{aligned}
\end{equation}
On the one hand, combining  the  H\"older inequality, the fundamental energy estimates $u,b \in L^\infty(0,T;L^2(\mathbb{R}^{3})) \cap L^2(0,T; \dot{W}^{1,2}\mathbb{R}^{3})$ and the Sobolev emberding theorem, we get 
\begin{equation}\label{2.8}\ba
	\|\nabla\pi\|_{L^1(0,T;L^{3/2}\mathbb{R}^{3})}
	&\leq C\|(u\cdot\nabla)u_j-(b\cdot\nabla)b_j\|_{L^1(0,T;L^{3/2}\mathbb{R}^{3})}\\ &\leq C\|u\|_{L^2(0,T;L^6(\mathbb{R}^{3}))}\|\nabla u\|_{L^2(0,T;L^2(\mathbb{R}^{3}))}
	+\|b\|_{L^2(0,T;L^6(\mathbb{R}^{3}))}\|\nabla b\|_{L^2(0,T;L^2(\mathbb{R}^{3}))}\\
	&\leq C \|\nabla u\|_{L^2(0,T;L^2(\mathbb{R}^{3}))}^2
	+\|\nabla b\|_{L^2(0,T;L^2(\mathbb{R}^{3}))}^2.
\ea\end{equation}
On the other hand, due to the weak $(1,1)$ bound of the Riesz operator \eqref{brl} and the fundamental energy estimates $u,b \in L^\infty(0,T;L^2(\mathbb{R}^{3})) \cap L^2(0,T; \dot{W}^{1,2}\mathbb{R}^{3})$, we infer that 
\be\label{2.9}\ba
	 \|\nabla\pi\|_{L^2(0,T;L^{1,\infty}(\mathbb{R}^{3}))}
 \leq& C\|(u\cdot\nabla)u_j-(b\cdot\nabla)b_j\|_{L^2(0,T;L^{1}\mathbb{R}^{3})}\\\leq & C\|u\|_{L^\infty(0,T;L^2(\mathbb{R}^{3}))}\|\nabla u\|_{L^2(0,T;L^2(\mathbb{R}^{3}))}
\\&+\|b\|_{L^\infty(0,T;L^2(\mathbb{R}^{3}))}\|\nabla b\|_{L^2(0,T;L^2(\mathbb{R}^{3}))}.
\ea\ee
Thus, we have the desired result \eqref{2.5}.
\end{proof}
\section{Energy conservation for the MHD  equations}  \label{sec3}
\setcounter{section}{3}\setcounter{equation}{0}
The proof of Theorem \ref{thm1.1} proceeds in two steps. We first derive energy equality from square integrability of the
pressure or from a dual mixed-norm condition on the pressure gradient
and the Els\"asser fields. We then use the natural pressure and energy
bounds to verify these hypotheses throughout \eqref{eq:P} and
\eqref{eq:G}.

\subsection{Renormalization in Els\"asser variables}
First,  we set
\begin{equation}\label{3.3}
	\begin{gathered}
		w=Z^\pm,\qquad v=Z^\mp,
	\end{gathered}
\end{equation}
Then \eqref{3.2} further implies 
\be\label{3.4}
\partial _{t}w_i+ v\cdot \nabla w_i-\s (\nu\nabla u_i\pm\eta\nabla b_i)+\partial_i\pi=0.
\ee

\begin{prop}\label{pro1}
	Let $(u,b,\pi)$ be a Leray--Hopf weak solution of \eqref{eq:mhd}.
	The energy identity \eqref{eq:energy} holds if $\pi\in L^2(0,T;L^2(\mathbb{R}^{3}))$, or if
	for some $1\le p\le\infty$ and $6/5\le q\le2$,
	\begin{equation}\label{eq:dual}
		\nabla\pi\in L^p(0,T;L^q(\mathbb{R}^{3})),\qquad Z^\pm\in L^{p^\prime}(0,T;L^{q^\prime}\mathbb{R}^{3}),
	\end{equation}
	where $p'$ and $q'$ are the H\"older conjugates of $p$ and $q$.
\end{prop}

\begin{proof}
	\underline{Step 1: Renormaliztion}
	
Let  $\varrho_\varepsilon$ be a smooth, nonnegative, compactly supported spatial mollofier of unit mass. Write $f^\varepsilon=\varrho_\varepsilon*f$ and fix a component $i$. Mollifying the $i$th component of equation \eqref{3.4} in space gives
\be\label{3.6}\ba
\partial _{t}w_i^\varepsilon+ (v\cdot \nabla w_i)^\varepsilon-\s (\nu\nabla u_i\pm\eta\nabla b_i)^\varepsilon+\partial_i\pi^\varepsilon=0.
\ea\ee
For each fixed $\varepsilon$, we claim that the mollified component  $w^\varepsilon$ is absolutely continuous in time. Since
$w,v\in L^\infty(0,T;L^2(\mathbb{R}^3))\cap L^2(0,T;\dot W^{1,2}(\mathbb{R}^3))$, combining 
Young's convolution inequality and H\"older's inequality with Lemma \ref{lem2.1} give
\begin{align*}
	\|(v\cdot \nabla w_i)^\varepsilon\|_{L^1(0,T;L^2(\mathbb{R}^{3}))}
	& \leq C \|\varrho_\varepsilon\|_{L^{2}(\mathbb{R}^{3})}\|v\|_{L^2(0,T;L^2(\mathbb{R}^{3}))}\|\nabla w_i\|_{L^2(0,T;L^2(\mathbb{R}^{3}))},\\
	\|\s (\nu\nabla u_i\pm\eta\nabla b_i)^\varepsilon\|_{L^1(0,T;L^2(\mathbb{R}^{3}))}
	&\le \|\nabla\varrho_\varepsilon\|_{L^1(\mathbb{R}^{3})} \|(\nu\nabla u_i\pm\eta\nabla b_i)\|_{L^1(0,T;L^2(\mathbb{R}^{3}))}\\
	&\le C\|\nabla\varrho_\varepsilon\|_{L^1(\mathbb{R}^{3})}\|(\nu\nabla u_i\pm\eta\nabla b_i)\|_{L^2(0,T;L^2(\mathbb{R}^{3}))},\\
	\|(\partial_i\pi)^\varepsilon\|_{L^1(0,T;L^2(\mathbb{R}^{3}))}
	&\le\|\varrho_\varepsilon\|_{L^{6/5}(\mathbb{R}^{3})}\|\partial_i\pi\|_{L^1(0,T;L^{3/2}\mathbb{R}^{3})}.
\end{align*}
Hence,  the mollified equation  \eqref{3.6} and the preceding bounds yield  $ w_i^\varepsilon\in W^{1,1}(0,T;L^2(\mathbb{R}^3))$. Its absolutely continuous representative coincides at every time with $\varrho_\varepsilon*w_i(t)$ by weak continuity. Thus $w_i^\varepsilon(t)\to w_i(t)$ strongly in $L^2(\mathbb{R}^{3}))$ for each $t\in[0,T]$, including both endpoints. We further get $w_i^\varepsilon(t)\to w_i(t)$ a.e. on $\mathbb{R}^{3}.$

Let $\beta \in C^2(\mathbb{R})$ satisfy $\beta(0)=\beta^{\prime}(0)=0, \beta^{\prime}, \beta^{\prime\prime}\in L^\infty(\mathbb{R})$. Integrating $\beta''$ from $0$ to $r$
and then integrating $\beta'$ between $a$ and $b$ gives
\be\label{3.7}
|\beta'(r)|\le\|\beta''\|_\infty|r|,\qquad
|\beta(a)-\beta(b)|\le\tfrac12\|\beta''\|_\infty(|a|+|b|)|a-b|.
\ee Multiplying \eqref{3.2} by $\beta^{\prime}(w^\varepsilon_i)$ integrating by parts over $(s,t)\times \mathbb{R}^3$ gives
\begin{equation}\label{3.8}
	\begin{aligned}
		&\int_{\R^3}\beta(w_i^\varepsilon(t)) d x-\int_{\R^3}\beta(w_i^\varepsilon(s)) d x
		+\int_s^t\int_{\R^3}\beta''(w_i^\varepsilon)(\mu\nabla u_i\pm \eta \nabla b_i)^\varepsilon\cdot\nabla w_i^\varepsilon dxd\tau\\
		=& -\int_s^t\int_{\R^3}(v\cdot \nabla w_i)^\varepsilon\beta'(w_i^\varepsilon) dxd\tau
		-\int_s^t\int_{\R^3}(\partial_i\pi)^\varepsilon\beta'(w_i^\varepsilon)dxd\tau.
	\end{aligned}
\end{equation}
For the first two endpoint integrals in  \eqref{3.8}, in light of the fundamental calculus theorem, we get, for $r\in \{s,t\}$,
\be\label{3.9}\ba
&\left|\int_{\mathbb{R}^3}  \beta(w^\varepsilon_i(r)) dx-\int_{\mathbb{R}^3}  \beta(w_i(r)) dx\right|\\
\leq &\left\|(w^\varepsilon_i(r)-u_i(r))\int_0^1\beta^{'}((1-\theta)w_i(x,t)+\theta w_i^\varepsilon(r))d\theta \right\|_{L^1(\mathbb{R}^{3}))}\\
\leq & C\|\beta^{''}\|_{L^\infty(\mathbb{R}^{3}))}\left((\|w_i^\varepsilon (r)\|_{L^2(\mathbb{R}^{3}))}+\|w_i(r)\|_{L^2(\mathbb{R}^{3}))}\right)\|w_i^\varepsilon (r)-w_i(r)\|_{L^2(\mathbb{R}^{3}))}\to 0,~ \text{as}~\varepsilon\to  0,
\ea\ee
where we have used $w_i^\varepsilon(t)\to w_i(t)$ strongly in $L^2(\mathbb{R}^{3}) $ for each $t\in[0,T]$.\\
For the dissipation term, by the dominated convergence theorem, together with the almost-everywhere convergence $w_i^\varepsilon\to w_i$, the continuity of $\beta^{''}$, and $\nabla u,\nabla b,\nabla w\in L^2(0,T;L^2(\mathbb{R}^{3}))$, we conclude that 
\be\label{3.10}\ba
&\left|\int_s^t\int_{\mathbb{R}^3}\beta^{''}(w_i^\varepsilon)(\nu\nabla u_i\pm \eta \nabla b_i)^\varepsilon \nabla w_i^\varepsilon -\beta^{''}(w_i)(\mu\nabla u_i\pm \eta \nabla b_i) \nabla w_i dxd\tau \right|\\
\leq &\bigg|\int_s^t\int_{\mathbb{R}^3}\beta^{''}(w_i^\varepsilon)\big(\nu(\nabla u_i^\varepsilon -\nabla u_i)\pm \eta (\nabla b_i^\varepsilon -\nabla b_i)\big)\nabla w_i^\varepsilon dxd\tau\\
&+\int_s^t\int_{\mathbb{R}^3}\beta^{''}(w_i^\varepsilon)(\nu \nabla u_i\pm \eta \nabla b_i) (\nabla w_i^\varepsilon -\nabla w_i) dxd\tau\\
&+\int_s^t\int_{\mathbb{R}^3}\big(\beta^{''}(w_i^\varepsilon)-\beta^{''}(w_i)\big)(\nu \nabla u_i\pm \eta \nabla b_i) \nabla w_i dxd\tau\bigg|\\
\leq &C\bigg(\|\beta^{''}\|_{L^\infty(\mathbb{R})}\left(\|\nabla u^\varepsilon_i -\nabla u_i\|_{L^2(\mathbb{R}^{3}))}+\|\nabla b^\varepsilon_i -\nabla b_i\|_{L^2(\mathbb{R}^{3}))}\right)\|\nabla w\|_{L^2(\mathbb{R}^{3}))}\\
&+\|\beta^{''}\|_{L^\infty(\mathbb{R})}\left(\|\nabla u_i\|_{L^2(\mathbb{R}^{3}))}+\|\nabla b_i\|_{L^2(\mathbb{R}^{3}))}\right)\|\nabla w_i^\varepsilon -\nabla w_i\|_{L^2(\mathbb{R}^{3}))}\\
&+\int_s^t\int_{\mathbb{R}^3} |\beta^{''}(w_i^\varepsilon)-\beta^{''}(w_i)| |(\nu \nabla u_i\pm \eta \nabla b_i) \nabla w_i |dxd\tau\bigg)\\
 \to& 0, ~\text{as} ~ \varepsilon \to 0. 
\ea\ee

To handle the transport term on the right-hand side of \eqref{3.8}, by virtue of the divergence-free condition and \eqref{3.2} and \eqref{3.3}, we have
$$\int_s^t\int_{\mathbb{R}^3} (v\cdot \nabla w_i^\varepsilon) \beta^{\prime}(w^\varepsilon_i) dxd\tau=\int_s^t\int_{\mathbb{R}^3} v\cdot \nabla  \beta (w^\varepsilon_i) dxd\tau=0,
$$
which together with the H\"older inequality yields
$$\ba
&\int_s^t\int_{\mathbb{R}^3} (v\cdot \nabla w_i)^\varepsilon \beta^{\prime}(w^\varepsilon_i) dxd\tau\\=&\int_s^t\int_{\mathbb{R}^3}\left[ (v\cdot\nabla w_i)^\varepsilon -v\cdot\nabla w_i^\varepsilon\right] \beta^{\prime}(w^\varepsilon_i) dxd\tau\\
=& \int_s^t\int_{\mathbb{R}^3} \left[ (v\cdot\nabla w_i)^\varepsilon- (v\cdot\nabla w_i)\right] \beta^{\prime}(w^\varepsilon_i) dxd\tau +\int_s^t\int_{\mathbb{R}^3} v\cdot\left[\nabla w_i -\nabla w_i^\varepsilon\right] \beta^{\prime}(w^\varepsilon_i) dxd\tau\\
\leq &C\| (v\cdot\nabla w_i)^\varepsilon- (v\cdot\nabla w_i)\|_{L^1(0,T;L^1(\mathbb{R}^{3}))}\\&+C \|v\|_{L^\infty(0,T;L^2(\mathbb{R}^{3}))}\|\nabla w_i -\nabla w_i^\varepsilon\|_{L^2(0,T;L^2(\mathbb{R}^{3}))}\to 0,~\text{as}~\varepsilon \to0.
\ea$$
Consequently, we find
\be\label{3.11}\lim_{\varepsilon\rightarrow0}\int_s^t\int_{\mathbb{R}^3} (v\cdot \nabla w_i)^\varepsilon \beta^{\prime}(w^\varepsilon_i) dxd\tau =0.\ee
It remains  to pass to the limit in the pressure term in \eqref{3.8} under pressure hypothesis.

{\bf Case 1:} $\pi \in L^2(0,T;L^2(\mathbb{R}^3)).$

Using the integration by parts, we arrive at
\be\label{3.12}
-\int_s^t\int_{\mathbb{R}^3} \partial_i \pi^\varepsilon \beta^{\prime}(w_i^\varepsilon) dxd\tau = \int_s^t\int_{\mathbb{R}^3}  \pi^\varepsilon \beta^{\prime\prime}(w_i^\varepsilon) \partial_i w_i^\varepsilon  dxd\tau.
\ee
To pass to the limit on the right-hand side,  we use the H\"older inequality to  obtain
\be\label{3.13}\ba
&\B| \int_s^t\int_{\mathbb{R}^3}  \pi^\varepsilon \beta^{\prime\prime}(w^\varepsilon_i) \partial_i w_i^\varepsilon  dxd\tau- \int_s^t\int_{\mathbb{R}^3}  \pi \beta^{\prime\prime}(w_i) \partial_i w_i  dxd\tau\B|\\
\leq&\|\pi^\varepsilon \partial_i w^\varepsilon _i -\pi \partial_i w_i \|_{L^1(0,T;L^1(\mathbb{R}^{3}))}\|\beta^{\prime\prime} (w^\varepsilon_i) \|_{L^\infty(0,T;L^\infty(\mathbb{R}^{3}))} \\&+\|\pi \partial_i w_i\|_{L^1(0,T; L^1(\mathbb{R}^{3}))}\|\beta^{\prime\prime} (w^\varepsilon_i)-\beta^{\prime\prime} (w_i)\|_{L^\infty(0,T;L^\infty(\mathbb{R}^{3}))}\\
\lesssim & \|\pi \|_{L^2(0,T;L^2(\mathbb{R}^{3}))}\|\nabla w\|_{L^2(0,T;L^2(\mathbb{R}^{3}))} \|\beta^{\prime\prime}\|_{L^\infty(0,T;L^\infty(\mathbb{R}^{3}))}.
\ea\ee
Since  $\pi \in L^2(0,T;L^2(\mathbb{R}^{3}))$ and  $\nabla w\in L^2(0,T;L^2(\mathbb{R}^{3}))$, the assumptions of $\beta$ in \eqref{3.7}  yield
\be\label{3.14}
\|\pi^\varepsilon \partial_i w^\varepsilon _i -\pi \partial_i w_i \|_{L^1(0,T;L^1(\mathbb{R}^{3}))}\to 0, ~\text{and}~ \beta^{\prime\prime} (w^\varepsilon_i)\to \beta^{\prime\prime} (w_i)~a.e. ~\text{as}~ \varepsilon \to 0.
\ee
Using  \eqref{3.13}  and \eqref{3.14}, we conclude by the dominated convergence theorem that
\be\label{3.15}
\lim_{\varepsilon\rightarrow0}\B| \int_s^t\int_{\mathbb{R}^3}  \pi^\varepsilon \beta^{\prime\prime}(w^\varepsilon) \partial_i w_i^\varepsilon  dxd\tau- \int_s^t\int_{\mathbb{R}^3}  \pi \beta^{\prime\prime}(w) \partial_i w_i  dxd\tau\B|=0.
\ee
Hence, taking the limits on both sides of \eqref{3.8}, combining \eqref{3.9}, \eqref{3.10}, \eqref{3.11} and \eqref{3.15}, we obtain
	\be\label{3.16}
\ba
	&\int_{\R^3}\beta(w_i(t)) d x-\int_{\R^3}\beta(w_i(s)) d x
+\int_s^t\int_{\R^3}\beta''(w_i)(\mu\nabla u_i\pm \eta \nabla b_i)\cdot\nabla w_i dxd\tau\\
 =&
\int_s^t\int_{\R^3}\pi \beta^{\prime\prime}(w_i) \partial_i w_i  dxd\tau.
\ea\ee

{\bf Case 2:} $	\nabla\pi\in L^p(0,T;L^q(\mathbb{R}^{3})),~ Z^\pm\in L^{p^\prime}(0,T;L^{q^\prime}\mathbb{R}^{3}),  ~\text{with}~ 1\leq  p\leq\infty$ and $6/5\leq q\leq2$.

For the term involving the pressure gradient in \eqref{3.8}, for any $1\leq p\leq \infty$ and $6/5\leq q\leq 2$, we derive from the H\"older's inequality  that
\be\label{3.17}\ba
&\|\partial_i \pi^\varepsilon \beta^{\prime}(w^\varepsilon_i) -\partial_i \pi \beta^{\prime}(w_i)\|_{L^1(0,T;L^1(\mathbb{R}^{3}))}\\
\lesssim& \|\partial_i \pi^\varepsilon -\partial_i \pi\|_{L^{p}(0,T;L^{q}(\mathbb{R}^{3}))}\|\beta^{\prime }(w^\varepsilon_i)\|_{{L^{p^\prime}(0,T;L^{q^\prime}(\mathbb{R}^{3}))}}
\\&+\|\partial_i \pi\|_{L^{p}(0,T;L^{q}\mathbb{R}^{3})}\|\beta^\prime(w^\varepsilon_i)-\beta^\prime(w_i)\|_{L^{p^\prime}(0,T;L^{q^\prime}\mathbb{R}^{3})}\\
\lesssim& \|\partial_i \pi\|_{L^{p}(0,T;L^{q}(\mathbb{R}^{3}))}
\|\beta^{\prime\prime}\|_{L^\infty(0,T;L^\infty(\mathbb{R}^{3}))}\|w_i\|_{L^{p^\prime}(0,T;L^{q^\prime}\mathbb{R}^{3})}
\lesssim C.
\ea\ee
Moreover, since $q\in [6/5, 2]$ and $q^\prime \in [2,6]$, the standard property of the mollifier gives 
$$\|\partial_i \pi^\varepsilon -\partial_i \pi\|_{L^{p}(0,T;L^{q}(\mathbb{R}^{3}))}\to 0 ~\text{and}~ \beta^{'}(w^\varepsilon_i ) \to \beta^{'}(w_i),~a.a.,~\text{as}~\varepsilon\to0, $$
which combines with \eqref{3.17} and the dominated convergence theorem  yields
\be\label{3.18}
\ba
\B|\int_s^t\int_{\mathbb{R}^3} \partial_i \pi^\varepsilon \beta^{\prime}(w^\varepsilon_i) dxd\tau- \int_s^t\int_{\mathbb{R}^3} \partial_i \pi \beta^{\prime}(w_i) dxd\tau\B| \to 0, ~\text{as}~\varepsilon \to0.
\ea\ee
It should be noted that the dominated convergence theorem also holds at  the both endpoint cases $p=1$ and $p=\infty$.
Hence, passing to the limit in \eqref{3.8}, we infer that
	\be\label{3.19}
\ba
	&\int_{\R^3}\beta(w_i(t)) d x-\int_{\R^3}\beta(w_i(s)) d x
+\int_s^t\int_{\R^3}\beta''(w_i)(\mu\nabla u_i\pm \eta \nabla b_i)\cdot\nabla w_i dxd\tau\\
=&-\int_s^t\int_{\R^3} \partial_i \pi \beta^{'}(w_i) dxd\tau.
\ea\ee

\underline{Step 2: Removal of the truncation.}

Choose an even cutoff function $\chi\in C_c^\infty((-2,2))$ with $0\le\chi\le1$ and $\chi=1$ on $[-1,1]$. For $R>0$ define
\begin{equation}\label{3.20}
	\beta_R''(z)=\chi(z/R),\qquad
	\beta_R'(z)=\int_0^z\chi(y/R)\,\mathrm{d}y,\qquad
	\beta_R(z)=\int_0^z\beta_R'(y)\,\mathrm{d}y .
\end{equation}
Thus $\beta_R$ is admissible in \eqref{3.16} and \eqref{3.19}
for each fixed $R$. Equality with the quadratic holds on $[-R,R]$.
Since $0\le\chi\le1$, one has $0\le\beta_R(r)\le r^2/2$ and
$\beta_R'(r)$ has the sign of $r$ with magnitude at most $|r|$. Therefore
\be\label{3.21}\ba
	|\beta_R(r)-r^2/2|&\le \tfrac12 r^2\mathbf 1_{\{|r|>R\}},\\
	|\beta_R'(r)-r|&\le |r|\mathbf 1_{\{|r|>R\}},\\
	|\beta_R''(r)-1|&\le \mathbf 1_{\{|r|>R\}} .
\ea\ee
{\bf The pressure hypothesis: $\pi\in L^2(0,T;L^2(\mathbb{R}^3))$.}

Taking $\beta = \beta_R$ in \eqref{3.16} and summing over $i=1,2,3$, we arrive at
\be\label{3.22}
\ba
	&\sum_{i=1}^{3}\int_{\R^3}\beta_R(w_i(t)) d x-\sum_{i=1}^{3}\int_{\R^3}\beta_R(w_i(s)) d x\\
	&
+\sum_{i=1}^{3}\int_s^t\int_{\R^3}\beta_R''(w_i)(\nu\nabla u_i\pm \eta \nabla b_i)\cdot\nabla w_i dxd\tau =
\sum_{i=1}^{3}\int_s^t\int_{\R^3}\pi \beta_R^{\prime\prime}(w_i) \partial_i w_i  dxd\tau.
\ea\ee
Since the divergence-free condition implies the cancellation
\be\label{3.23}\sum_{i=1}^{3}\int_s^t\int_{\mathbb{R}^3} \pi \partial_i w_i dxd\tau=0,\ee
then combining \eqref{3.21}, the assumption $\pi \in L^2(0,T;L^2(\mathbb{R}^{3})) $ and $\nabla w\in L^2(0,T;L^2(\mathbb{R}^{3}))$ with  the dominated convergence theorem allow us to obtain
\be\label{3.24}\ba
&\B|\sum_{i=1}^{3}\int_s^t\int_{\mathbb{R}^3} \pi \beta_R^{\prime\prime}(w_i) \partial_i w_i dxd\tau\B|\\=&\B|\sum_{i=1}^{3}\int_s^t\int_{\mathbb{R}^3} \pi \left(\beta_R^{\prime\prime}(w_i) -1\right)\partial_i w_i dxd\tau\B|\\
\leq&C \int_s^t\int_{\mathbb{R}^3} \pi  |\nabla w|  \mathrm{1}_{\{|u|>R\}} dxd\tau \to 0,~\text{as}~R\to \infty.
\ea\ee
In view of  \eqref{3.21} and dominated convergence theorem, we have
\be\label{3.25}\ba
&\sum_{i=1}^{3}\int_{\mathbb{R}^3}\beta_R(w_i(t))dx \to \int_{\mathbb{R}^3} \f{|w(t)|^2}{2} dx,\\
&\sum_{i=1}^{3}\int_{\mathbb{R}^3}\beta_R(w_i(s))dx \to \int_{\mathbb{R}^3} \f{|w(s)|^2}{2} dx,~\text{as}~ R\to \infty\\ 
\ea\ee
It is straightforward to show that
$$(\nu\nabla u\pm\eta\nabla b):\nabla Z^\pm
=\nu|\nabla u|^2+\eta|\nabla b|^2
\pm(\nu+\eta)\nabla u\cdot\nabla b,$$ 
which leads to
$$\sum_\pm(\nu\nabla u\pm\eta\nabla b):\nabla Z^\pm
=2\nu|\nabla u|^2+2\eta|\nabla b|^2.$$ 
Combining this and \eqref{3.21}, we deduce from dominated convergence theorem that
\be\label{3.26}\ba
&\sum_\pm\sum_{i=1}^{3}\int_s^t\int_{\R^3}\beta_R''(w_i)(\nu\nabla u_i\pm \eta \nabla b_i)\cdot\nabla w_i dxd\tau \\
 \to &\int_s^t\int_{\mathbb{R}^3}2\big(\nu|\nabla u|^2+\eta|\nabla b|^2\big)  dxd\tau, ~\text{as}~ R\to \infty.
\ea\ee
Then passing to the limits in \eqref{3.22} as  $R\to\infty$,  using  \eqref{3.24}-\eqref{3.26} and summing the both signs, we obtain 
\be\label{3.27}\ba
&\sum_\pm\int_{\mathbb{R}^3} \f{|Z^\pm(x,t)|^2}{2} dx-\sum_\pm\int_{\mathbb{R}^3} \f{|Z^\pm(x,s)|^2}{2} dx\\=& \int_s^t\int_{\mathbb{R}^3}2\big(\nu|\nabla u|^2+\eta|\nabla b|^2\big)  dxd\tau.
\ea\ee
It follows from Els\"asser transformation that
\be\label{3.28}\ba
 \frac12\sum_{\pm}\|Z^\pm(\tau)\|_{L^{2}(\mathbb{R}^{3})}^2
=\int_{\R^3}(|u(\tau)|^2+|b(\tau)|^2) d x.
\ea\ee 
Combining \eqref{3.27} and \eqref{3.28}, we get the energy identity
\be\label{3.30}
\int_{\R^3}(|u(t)|^2+|b(t)|^2) d x +\int_s^t\int_{\mathbb{R}^3}2\big(\nu|\nabla u|^2+\eta|\nabla b|^2\big)dxd\tau=\int_{\R^3}(|u(s)|^2+|b(s)|^2) d x.
\ee
{\bf The pressure-gradient hypothesis:} $	\nabla\pi\in L^p(0,T;L^q(\mathbb{R}^{3})),~ Z^\pm\in L^{p^\prime}(0,T;L^{q^\prime}\mathbb{R}^{3}),  ~\text{with}~ 1\leq  p\leq\infty$ and $6/5\leq q\leq2$.

As in the derivation of \eqref{3.22}, we set $\beta = \beta_R$ in \eqref{3.19} and sum over $i=1,2,3$ and the signs to obtain
\be\label{3.31}
\ba
	&\sum_\pm\sum_{i=1}^{3}\int_{\R^3}\beta_R(w_i(t)) d x-\sum_\pm\sum_{i=1}^{3}\int_{\R^3}\beta_R(w_i(s)) d x\\
&+\sum_\pm\sum_{i=1}^{3}\int_s^t\int_{\R^3}\beta_R''(w_i)(\mu\nabla u_i\pm \eta \nabla b_i)\cdot\nabla w_i dxd\tau\\
&\qquad=-\sum_\pm\sum_{i=1}^{3}\int_s^t\int_{\R^3} \partial_i \pi \beta_R^{'}(w_i) dxd\tau.
\ea\ee
To recover the energy identity, it remains to show that the pressure term vanishes as $R\to \infty$. 
Before going further, we claim that 
\be\label{3.31-1}\int_{\mathbb R^3}w\cdot\nabla\pi d x=0.\ee
Actually, at almost every fixed time, $\nabla\pi\in L^q(\mathbb{R}^{3}))$, $w\in L^{q'}\mathbb{R}^{3})$,
and the Sobolev inequality gives $\pi\in L^{q^*}\mathbb{R}^{3})$ with
$1/q^*=1/q-1/3$. Let $\zeta_M(x)=\zeta(x/M)$, where
$\zeta\in C_c^\infty(\mathbb R^3)$ equals one on the unit ball and
vanishes outside the ball of radius two. Testing $\s w=0$ with
$\zeta_M\pi\in W^{1,q}\mathbb{R}^{3})$ by density gives
\[
\int_{\mathbb R^3}\zeta_M w\cdot\nabla\pi d x
=-\int_{\mathbb R^3}\pi\,w\cdot\nabla\zeta_M d x .
\]
Let $A_M=\{x:M<|x|<2M\}$. The absolute value of the right-hand side is
at most
$\|\nabla\zeta_M\|_{L^{3}(\mathbb{R}^{3})}\|w\|_{q'}\|\pi\|_{L^{q^*}(A_M)}$,
which tends to zero since $\|\nabla\zeta_M\|_{L^{3}(\mathbb{R}^{3})}=\|\nabla\zeta\|_{L^{3}(\mathbb{R}^{3})}$
and $q^*<\infty$. The integrability of $w\cdot\nabla\pi$ in space
then gives $\int_{\mathbb R^3}w\cdot\nabla\pi d x=0$ at almost every
time.  

Using this cancellation and \eqref{3.21} gives
\be\label{3.32}\ba
&|\sum_{i=1}^{3}\int_s^t\int_{\mathbb{R}^3} \partial_i \pi \beta_R^{\prime}(w_i)  dxd\tau|\\
\lesssim & |\int_s^t\int_{\mathbb{R}^3} \sum_{i=1}^{3}\partial_i \pi \left(\beta_R^{\prime}(w_i)  -w_i\right)dxd\tau|\\
\lesssim &\|\nabla \pi\|_{L^p(0,T;L^q(\mathbb{R}^{3}))} \|w\mathrm{1}_{\{|w|>R\}}\|_{L^{p^{\prime}}(0,T;L^{q^{\prime}}\mathbb{R}^{3})}\\
\to &0 ,~\text{as} ~R\to \infty,
\ea\ee
in which the limit follows by dominated convergence against
$|\nabla\pi|\,|w|\in L^1(0,T;L^1(\mathbb{R}^{3}))$, also when $p'=\infty$.
Combining \eqref{3.25}, \eqref{3.26}, and \eqref{3.32} gives the energy identity
\begin{equation*}
\int_{\R^3}(|u(t)|^2+|b(t)|^2) d x +\int_s^t\int_{\mathbb{R}^3}2\big(\nu|\nabla u|^2+\eta|\nabla b|^2\big)=\int_{\R^3}(|u(s)|^2+|b(s)|^2) d x.
\end{equation*}
Then, we complete the proof of Proposition \ref{pro1}.
	\end{proof}
It is a position to prove Theorem \ref{thm1.1}.
\begin{proof}[Proof of Theorem \ref{thm1.1}]
 
{\bf Case 1:} Suppose that  $\pi\in L^p(0,T;L^q(\mathbb{R}^{3}))$ with $\f{1}{p}+\f{3}{q}\leq 2, \f{3}{2}\leq q<2$.

The interpolation helps us to get, for \(q\leq2\),
\be\label{eq:phigh}
\|\pi\|_{L^2(\mathbb{R}^3)}
\le C\,
\|\pi\|_{L^q(\mathbb{R}^3)}^{\frac{q}{2(3-q)}}
\|\pi\|_{L^3(\mathbb{R}^3)}^{\frac{6-3q}{2(3-q)}} .
\ee
Time integration yields that
\[
\int_0^T \|\pi\|_{L^2(\mathbb{R}^3)}^2\,ds
\le C \int_0^T
\|\pi\|_{L^q(\mathbb{R}^3)}^{\frac{2q}{3-q}}
\|\pi\|_{L^3(\mathbb{R}^3)}^{\frac{3(2-q)}{3-q}}\,ds ,
\]
which together with the H\"older inequality leads to
\[
\int_0^T \|\pi\|_{L^2(\mathbb{R}^3)}^2\,ds
\le C
\left(\int_0^T
\|\pi\|_{L^q(\mathbb{R}^3)}^{\frac{2q}{2q-3}}\,ds
\right)^{\frac{2q-3}{3-q}}
\left(\int_0^T \|\pi\|_{L^3(\mathbb{R}^3)}\,ds
\right)^{\frac{3(2-q)}{3-q}}.
\]
Then combining \eqref{2.4} in Lemma \ref{lem2.1}, we discover that
\[
\int_0^T \|\pi\|_{L^2(\mathbb{R}^3)}^2\,ds
\le C
\left(\int_0^T
\|\pi\|_{L^q(\mathbb{R}^3)}^{\frac{2q}{2q-3}}\,ds
\right)^{\frac{2q-3}{3-q}} .
\]
Applying  Proposition \ref{pro1}, we get  the energy identity. 
	
{\bf Case 2:} Assume that  $\pi\in L^p(0,T;L^q(\mathbb{R}^{3}))$ with $1/p+1/q=1,  2\le q\le\infty$.

From the interpolation inequality, we arrive at, for $q>2$,
\be\label{eq:plow}
\|\pi\|_{L^2(\mathbb{R}^3)}^2
\le
\|\pi\|_{L^{1,\infty}(\mathbb{R}^3)}^{\frac{q-2}{2(q-1)}}
\|\pi\|_{L^q(\mathbb{R}^3)}^{\frac{q}{2q-2}} .
\ee
Performing a time integration, we infer that
\[
\begin{aligned}
	\int_0^T \|\pi\|_{L^2(\mathbb{R}^3)}^2\,ds
	&\le \int_0^T
	\|\pi\|_{L^{1,\infty}(\mathbb{R}^3)}^{\frac{q-2}{q-1}}
	\|\pi\|_{L^q(\mathbb{R}^3)}^{\frac{q}{q-1}}\,ds \\
	&\le
	\|\pi\|_{L^\infty(0,T;\,L^{1,\infty}(\mathbb{R}^3))}^{\frac{q-2}{q-1}}
	\int_0^T \|\pi\|_{L^q(\mathbb{R}^3)}^{\frac{q}{q-1}}\,ds .
\end{aligned}
\]
Invoking  \eqref{2.4} in Lemma \ref{lem2.1}, we conclude that
\[
\begin{aligned}
	\int_0^T \|\pi\|_{L^2(\mathbb{R}^3)}^2\,ds
	\le
	C
	\int_0^T \|\pi\|_{L^q(\mathbb{R}^3)}^{\frac{q}{q-1}}\,ds .
\end{aligned}
\]
By Proposition \ref{pro1}, the assumption $\pi\in L^p(0,T;L^q(\mathbb{R}^{3}))$ with $ \f{1}{p}+\f{1}{q}\leq 1,  2<q<\infty$ therefore gives the energy identity.

{\bf Case 3:} Assume $\nabla\pi\in L^p(0,T;L^q(\mathbb{R}^{3})),~ \text{with } \f{1}{p}+\f{3}{q}\leq 3,\ \ 1\leq  q\leq \frac{6}{5}$.

We deduce from the interpolation inequality that
\[
  \|\nabla\pi\|_{L^{6/5}(\mathbb{R}^3)}
  \le
  \|\nabla\pi\|_{L^q(\mathbb{R}^3)}^{\frac{q}{6-4q}}
  \|\nabla\pi\|_{L^{3/2}(\mathbb{R}^3)}^{\frac{6-5q}{6-4q}} .
\]
Performing a time integration, we obtain
\[
\begin{aligned}
  \int_0^T \|\nabla\pi\|_{L^{6/5}(\mathbb{R}^3)}^2\,dt
  &\le \int_0^T
    \|\nabla\pi\|_{L^q(\mathbb{R}^3)}^{\frac{q}{3-2q}}
    \|\nabla\pi\|_{L^{3/2}(\mathbb{R}^3)}^{\frac{6-5q}{3-2q}}\,dt\\
  &\le
    \left(\int_0^T
      \|\nabla\pi\|_{L^q(\mathbb{R}^3)}^{\frac{q}{3q-3}}\,dt
    \right)^{\frac{3q-3}{3-2q}}
    \left(\int_0^T
      \|\nabla\pi\|_{L^{3/2}(\mathbb{R}^3)}\,dt
    \right)^{\frac{6-5q}{3-2q}} .
\end{aligned}
\]
Then  combining \eqref{2.5} in Lemma \ref{lem2.1}  implies 
\[
  \int_0^2 \|\nabla\pi\|_{L^{6/5}(\mathbb{R}^3)}^2\,dt
  \le C
  \left(\int_0^T
    \|\nabla\pi\|_{L^q(\mathbb{R}^3)}^{\frac{q}{3q-3}}\,dt
  \right)^{\frac{3q-3}{3-2q}} .
\]
Thus the assumption $\nabla \pi\in L^{p}(0,T;L^{q}(\mathbb{R}^{3}))~ \text{with } \f{1}{p}+\f{3}{q}\leq 3,\ \ 1\leq  q\leq \frac{6}{5}$ gives $\nabla \pi \in L^2(0,T;L^{\f{6}{5}}(\mathbb{R}^{3}))$. Together with $w\in L^2(0,T;L^6(\mathbb{R}^{3}))$,  at $q=1$ the assumption gives $p=\infty$; at $q=6/5$ it gives $p\ge2$, this verifies the dual integrability conditions in Proposition \ref{pro1}. Hence, the proof of this case is completed.

{\bf Case 4:} Assume $\nabla\pi\in L^p(0,T;L^q(\mathbb{R}^{3})), ~~\text{with }~ \f{2}{p}+\f{3}{q}\leq \frac{7}{2},~ \frac{6}{5}\leq  q\leq 2$.

First let $6/5\le q\le2$. For $2\le\ell\le6$ and $r$ defined by
$2/r+3/\ell=3/2$, interpolate between
$Z^\pm\in L^\infty(0,T;L^2(\mathbb{R}^{3}))$ and $Z^\pm\in L^2(0,T;L^6(\mathbb{R}^{3}))$, we conclude by the Sobolev  inequality that
\begin{equation}\label{sampleinterplation}
	\|Z^\pm\|_{L^r(0,T;L^\ell\mathbb{R}^{3})}
	\lesssim
	\|Z^\pm\|_{L^\infty(0,T;L^2(\mathbb{R}^{3}))}^{3/\ell-1/2}
	\|\nabla Z^\pm\|_{L^2(0,T;L^2(\mathbb{R}^{3}))}^{3/2-3/\ell}.
\end{equation}
Take $\ell=q'$. The relation gives $1/r=3/(2q)-3/4$,
and the assumed bound on $2/p+3/q$ gives $1/r\le1/p'$.
Thus $Z^\pm\in L^{p'}(0,T;L^{q'}\mathbb{R}^{3})$ by the finite time interval.
At $(p,q)=(1,2)$, this uses precisely $Z^\pm\in L^\infty(0,T;L^2(\mathbb{R}^{3}))$.

For $2<q\le\infty$, the hypothesis gives
$\nabla\pi\in L^1(0,T;L^q(\mathbb{R}^{3}))$ by time embedding. By \eqref{2.5},
$\nabla\pi\in L^1(0,T;L^{3/2}\mathbb{R}^{3})$. Choose $\theta\in(0,1)$ so that
$1/2=\theta/q+2(1-\theta)/3$. Spatial interpolation and
H\"older's inequality in time give
\[
\|\nabla\pi\|_{L^1(0,T;L^2(\mathbb{R}^{3}))}
\le \|\nabla\pi\|_{L^1(0,T;L^q(\mathbb{R}^{3}))}^{\theta}
\|\nabla\pi\|_{L^1(0,T;L^{3/2}\mathbb{R}^{3})}^{1-\theta}.
\]
This includes $q=\infty$ and reduces the proof to the dual pair
$(1,2)$. Proposition~\ref{pro1} now gives \eqref{eq:energy} for every
branch of the theorem. Proposition \ref{pro1} now gives the energy identity in the remaining case.
\end{proof}

		\section*{Acknowledgements}

  Ye was partially sponsored by the Training Plan for Young Backbone Teachers in Colleges and Universities of Henan Province (No. 2024GGJS022).  Wang was partially supported by the
National Natural Science Foundation of China under grant (No. 11971446 and No. 12071113), sponsored
by Natural Science Foundation of Henan (No. 232300421077) and by Fundamental Research Fund of
Zhengzhou University of Light Industry (No. 23XJCYJ078).

\section*{Data  availability}
No new data were created or analysed during this study. Data sharing is not applicable
to this article.

\section*{Declarations}

 The authors declare that they have no conflict of interest.

\end{document}